\documentclass[11pt]{amsart}
\usepackage{amsmath,amssymb,amsthm}
\usepackage{booktabs}
\usepackage[margin=1.15in]{geometry}
\usepackage{hyperref}

\newtheorem{theorem}{Theorem}[section]
\newtheorem{proposition}[theorem]{Proposition}
\newtheorem{lemma}[theorem]{Lemma}

\theoremstyle{definition}

\theoremstyle{remark}
\newtheorem{remark}[theorem]{Remark}
\newtheorem{question}[theorem]{Question}

\newcommand{\Q}{\mathbb{Q}}
\newcommand{\Z}{\mathbb{Z}}
\newcommand{\rank}{\operatorname{rank}}
\IfFileExists{ot2wncyr.fd}{%
  \DeclareFontEncoding{OT2}{}{}%
  \DeclareFontSubstitution{OT2}{wncyr}{m}{n}%
  \newcommand{\Sha}{\mbox{\textcyr{Sh}}}%
}{%
  \newcommand{\Sha}{\mathrm{Sha}}%
}

\title[Diophantine chains and elliptic curves]{Diophantine chains and elliptic curves\\ of rank two and three}

\author{Seungjae Lee}
\address{Department of Mathematics, Kyungpook National University, Daegu 41566, Republic of Korea}
\email{seungjae@knu.ac.kr}

\author{Ilker Inam}
\address{Department of Mathematics, Faculty of Science, Bilecik Seyh Edebali University, 11200 Bilecik/Turkey}
\email{ilker.inam@bilecik.edu.tr}


\begin{document}

\begin{abstract}
Let $F_n$ denote the Fibonacci numbers. In a recent paper \cite{Du26},
Dujella found a second generic point on the elliptic curves induced by the Fibonacci triples
$\{F_{2m},F_{2m+2},F_{2m+4}\}$ for odd $m$. For even $m$ no such point is
known, although some of these curves, such as the one induced by
$\{F_8,F_{10},F_{12}\}$, have rank $2$. We embed these triples into a larger
family. Starting from the Diophantine triple
$\{k-1,k+1,4k\}$ and repeatedly discarding the smallest element and completing
the remaining pair to a regular triple, we obtain the sequence
$a_n(k)=kF_n^2+F_nF_{n-3}$, which for $k=2$ reduces to $F_{2n}$.
We show that every consecutive triple of a sequence of the form $G_nH_n$, with
$G,H$ Fibonacci-type sequences satisfying $G_0H_1-G_1H_0=\pm2$, is a regular
Diophantine triple. We then give a simple criterion producing rational points
on $y^2=(ax+1)(bx+1)(cx+1)$ from a linear relation $\alpha a+\beta b+\gamma c=0$.
Along the chain $a_n(k)$ this criterion applies with coefficients independent
of $k$ if and only if $2F_{n+1}^2-(-1)^n$ is a perfect square. By Alekseyev's
determination of the common terms of the Fibonacci and Pell sequences, this
happens only for $n=4$. The corresponding family
\[
\{9k+3,\;25k+5,\;64k+16\}
\]
induces a rational elliptic surface whose Mordell--Weil group over
$\overline{\Q}(k)$ is generated, modulo torsion, by two explicit sections; in
particular its rank over $\Q(k)$ is exactly $2$. On the genus-zero
subfamily where four consecutive terms of the chain form a rational
Diophantine quadruple, the rank over the function field is exactly $3$.
We also present
numerical data on the rank and $2$-Selmer rank distribution in the family
$n=4$ for $k\le1000$, partly conditional on GRH.
\end{abstract}

\maketitle

\section{Introduction}

A set of $m$ positive integers is called a \emph{Diophantine $m$-tuple} if the
product of any two of its elements increased by $1$ is a perfect square. The
Diophantine quadruple $\{1,3,8,120\}$ was found by Fermat, and Baker and Davenport
\cite{BD} showed that $120$ is the only positive integer extending $\{1,3,8\}$
to a Diophantine quadruple. Dujella \cite{Du04} proved that there is no
Diophantine sextuple and that there are only finitely many Diophantine
quintuples, and He, Togb\'e and Ziegler \cite{HTZ} proved that there is no
Diophantine quintuple.

Elliptic curves enter naturally. To a Diophantine triple $\{a,b,c\}$ one
associates the elliptic curve
\begin{equation}\label{eq:curve}
E:\quad y^2=(ax+1)(bx+1)(cx+1),
\end{equation}
which contains the $2$-torsion points $(-1/a,0)$, $(-1/b,0)$, $(-1/c,0)$ and
the point $P=(0,1)$. Any $d$ extending $\{a,b,c\}$ to a Diophantine quadruple
gives a point on \eqref{eq:curve} with $x$-coordinate $d$, and curves of this
form have been used to construct elliptic curves of large rank with
prescribed torsion; see \cite{Du01,Du24}. A triple $\{a,b,c\}$ with
$ab+1=r^2$ is \emph{regular} if $c=a+b\pm2r$.

Two classical one-parameter families are the triples $\{k-1,k+1,4k\}$, whose
extension problem was solved in \cite{Du97} and whose elliptic curves were
studied in \cite{Du00}, and the Fibonacci triples $\{F_{2m},F_{2m+2},F_{2m+4}\}$,
studied in \cite{Du01,Du24} and recently in \cite{Du26}. In \cite{Du26}, Dujella
exhibits for odd $m\ge3$ a second point $Q_m$, independent of $P$. This shows
that the odd-index Fibonacci curves have rank at least $2$, and that the
corresponding one-parameter family has generic rank $2$, while for even $m$
the generic rank is $1$. For even $m$, parity predicts rank $2$ when the root
number is $+1$, as for the curve $E_4$ coming from $\{21,55,144\}$, but
Dujella's construction gives no second point. Trying to understand where the
second point of $E_4$ comes from led us outside the Fibonacci family
altogether.

The starting point of this paper is the observation that both families
are slices of a single family of triples, indexed by a position $n$ in a
chain and a parameter $k$. Starting from $\{k-1,k+1,4k\}$
and repeatedly discarding the smallest element of the triple and completing
the two largest ones to a regular triple, we obtain the sequence
\begin{equation}\label{eq:chain}
a_n(k)=kF_n^2+F_nF_{n-3}=F_nH_n,\qquad H_n=(k-1)F_n+2F_{n-1},
\end{equation}
with $a_1,a_2,a_3=k-1,k+1,4k$. For $k=2$ we have $H_n=L_n$, where $L_n$ denotes the Lucas numbers
($L_0=2$, $L_1=1$, $L_{n+2}=L_{n+1}+L_n$), hence
$a_n(2)=F_nL_n=F_{2n}$.\footnote{For each fixed $k$, the sequence
$(a_n(k))_n$ satisfies $a_{n}=2a_{n-1}+2a_{n-2}-a_{n-3}$. The slices
$k=2,3,4$ appear in the OEIS \cite{OEIS} as A001906, A079472 and A226205
(up to a shift of index), and the sequence $2F_{n+1}^2-(-1)^n$ of
Theorem~\ref{thm:unique} is A061646.} The parameter $k$ is used in two
ways. When $k\ge2$ is an integer, all $a_n(k)$ with $n\ge1$ are positive,
so the triples below are Diophantine triples in positive integers; for the
triples with $n=4$ it suffices that $k\ge0$. In
Theorems~\ref{thm:main} and~\ref{thm:rank3}, on the other hand, $k$
(respectively $t$) is an indeterminate, and the curves are considered over
the corresponding rational function field.

Let $E_{n,k}$ denote the curve \eqref{eq:curve} induced by the triple
$\{a_n(k),a_{n+1}(k),a_{n+2}(k)\}$. Thus Dujella's Fibonacci family
$\{F_{2m},F_{2m+2},F_{2m+4}\}$ is the slice $k=2$ of the triples
$\{a_n(k),a_{n+1}(k),a_{n+2}(k)\}$. Here we fix instead the position $n=4$
and let $k$ vary. This gives the one-parameter family
\[
\{a_4(k),a_5(k),a_6(k)\}=\{9k+3,\;25k+5,\;64k+16\},
\]
which meets the Fibonacci family only at $k=2$, in Dujella's curve
$E_4=E_{4,2}$. Our main results are the following.

\begin{theorem}\label{thm:main}
Let $k$ be an indeterminate and consider the curve $E_{4,k}$ over $\Q(k)$,
induced by $\{a_4(k),a_5(k),a_6(k)\}=\{9k+3,25k+5,64k+16\}$:
\[
E_{4,k}:\quad y^2=\bigl((9k+3)x+1\bigr)\bigl((25k+5)x+1\bigr)\bigl((64k+16)x+1\bigr).
\]
Then:
\begin{enumerate}
\item[(i)] $E_{4,k}$ contains the point
\[
R=\left(\frac{3}{40(3k+1)},\;\frac{7(39k+11)}{40(3k+1)}\right),
\]
and $R$ is independent of $P=(0,1)$;
\item[(ii)] $E_{4,k}(\overline{\Q}(k))=E_{4,k}(\Q(k))=\Z P\oplus\Z R\oplus
E_{4,k}(\Q(k))_{\rm tors}$, where the torsion subgroup consists of the four
$2$-torsion points, so that $E_{4,k}(\Q(k))_{\rm tors}\cong\Z/2\Z\times\Z/2\Z$;
in particular, $\rank E_{4,k}(\Q(k))=2$;
\item[(iii)] $\rank E_{4,k_0}(\Q)\ge2$ for all but finitely many $k_0\in\Q$.
\end{enumerate}
\end{theorem}

The proof of (ii) uses the Shioda--Tate formula for the rational elliptic
surface attached to $E_{4,k}$ and Shioda's height pairing, and requires no
computation of ranks of specializations. An alternative, computational proof of the upper
bound by an injective specialization is given in Section~\ref{sec:family}.

The point $R$ is not an isolated accident. It is one of three points coming
from a single linear relation between the elements of the triple, and the
same mechanism can be examined at every position $n$ of the chain.

\begin{theorem}\label{thm:unique}
For $n\ge1$, the triple $\{a_n(k),a_{n+1}(k),a_{n+2}(k)\}$ satisfies, up to
scaling, exactly one linear relation with coefficients independent of $k$.
The construction of Lemma~\ref{lem:linear} applied to this relation produces
a point on $E_{n,k}$ defined over $\Q(k)$ if and only if $n=4$.
\end{theorem}

The proof of Theorem~\ref{thm:unique} reduces to deciding when $F_{n+1}$ is a
Pell number, and uses Alekseyev's theorem \cite{Al} that the only common terms
of the Fibonacci and Pell sequences are $0,1,2,5$.

For $k=2$ the curve $E_{4,2}$ is induced by $\{21,55,144\}=\{F_8,F_{10},F_{12}\}$,
which is Dujella's curve $E_4$ from \cite{Du26}. Theorem~\ref{thm:main}
answers the question raised above: the points $P$ and $R$, defined over the
whole family $E_{4,k}$, specialize at $k=2$ to independent points of $E_4$
(the determinant of their height pairing matrix is $\approx6.355$). In fact,
the regulator of $E_4(\Q)$ computed from a saturated basis equals this
determinant, so $P$ and $R$ generate $E_4(\Q)$ modulo torsion. Thus, for
$E_4$, the point $R$ plays the role that $Q_m$ plays for odd $m$.

The family $E_{4,k}$ contains a rank-three subfamily, coming from a
Diophantine quadruple formed by four consecutive terms of the chain.

\begin{theorem}\label{thm:rank3}
Let $t$ be an indeterminate and put $k=(t-1)(t-3)/(32t)$. Then
\[
\{a_3(k),a_4(k),a_5(k),a_6(k)\}=\{4k,\,9k+3,\,25k+5,\,64k+16\}
\]
is a rational Diophantine quadruple, and $E_{4,k}$ contains the point
\[
Q=\Bigl(4k,\ (6k+1)(10k+1)\,\frac{t^2-3}{2t}\Bigr)
\]
defined over $\Q(t)$. Moreover
$E_{4,k}(\Q(t))_{\rm tors}\cong\Z/2\Z\times\Z/2\Z$ and
$\rank E_{4,k}(\Q(t))=3$, with $P$, $R$ and $Q$ independent.
\end{theorem}

\section{Diophantine chains}

We call an integer sequence $(G_n)_{n\in\Z}$ \emph{of Fibonacci type} if
$G_{n+2}=G_{n+1}+G_n$ for all $n$.

\begin{proposition}\label{prop:chain}
Let $G$ and $H$ be sequences of Fibonacci type, and put
$\Delta=G_0H_1-G_1H_0$ and $a_n=G_nH_n$. Then for every $n$:
\begin{align}
G_nH_{n+1}-G_{n+1}H_n&=(-1)^n\Delta,\label{eq:D1}\\
G_nH_{n+2}-G_{n+2}H_n&=(-1)^n\Delta.\label{eq:D2}
\end{align}
Put $r_n=\tfrac12(G_nH_{n+1}+G_{n+1}H_n)$ and $s_n=\tfrac12(G_nH_{n+2}+G_{n+2}H_n)$. Then
\[
a_na_{n+1}+\tfrac{\Delta^2}{4}=r_n^2,\qquad
a_na_{n+2}+\tfrac{\Delta^2}{4}=s_n^2,\qquad
a_{n+2}=a_n+a_{n+1}+2r_n.
\]
In particular, if $\Delta=\pm2$ and $a_n,a_{n+1},a_{n+2}$ are positive, then
$\{a_n,a_{n+1},a_{n+2}\}$ is a regular Diophantine triple.
\end{proposition}

\begin{proof}
Let $D_n=G_nH_{n+1}-G_{n+1}H_n$. Using the recurrence,
$D_{n+1}=G_{n+1}(H_n+H_{n+1})-(G_n+G_{n+1})H_{n+1}=-D_n$, and $D_0=\Delta$.
This proves \eqref{eq:D1}. Similarly,
$G_nH_{n+2}-G_{n+2}H_n=G_n(H_n+H_{n+1})-(G_n+G_{n+1})H_n=D_n$, which gives
\eqref{eq:D2}.

The two square identities follow from $(u+v)^2-(u-v)^2=4uv$, applied to
$u=G_nH_{n+1}$, $v=G_{n+1}H_n$ and to $u=G_nH_{n+2}$, $v=G_{n+2}H_n$.
Finally,
\[
a_{n+2}=(G_n+G_{n+1})(H_n+H_{n+1})=a_n+a_{n+1}+2r_n.
\]
If $\Delta=\pm2$, then $(2r_n)^2=4(a_na_{n+1}+1)$, so $2r_n$ is even and
$r_n\in\Z$. The same argument gives $s_n\in\Z$.
\end{proof}

Identities of this kind are closely related to classical identities for
generalized Fibonacci numbers and to the construction of regular Diophantine
triples from them; see \cite{Du96}, and \cite{DD02} for a related
generalization involving binary recurrences. In what follows, the role of
Proposition~\ref{prop:chain} is mainly to fix notation for the chain; the
substance lies in the application of Lemma~\ref{lem:linear} in the proof of
Theorem~\ref{thm:unique}.

Taking $G=F$ and $H_0=2$, $H_1=k-1$ gives $\Delta=-2$ and the sequence
\eqref{eq:chain}. Since $a_{n+2}=a_n+a_{n+1}+2r_n$ and the sequence is
increasing for $n\ge1$ and $k\ge2$, each triple
$\{a_{n+1},a_{n+2},a_{n+3}\}$ is obtained from $\{a_n,a_{n+1},a_{n+2}\}$ by
discarding the smallest element and completing the two remaining ones to the
regular triple $\{a,b,a+b+2r\}$; the other completion, $a+b-2r$, gives back
the discarded element $a_n$. This is the chain described in the introduction. The first
terms are
\[
k-1,\; k+1,\; 4k,\; 9k+3,\; 25k+5,\; 64k+16,\; 169k+39,\;\dots
\]
Besides $\{a_1,a_2,a_3\}=\{k-1,k+1,4k\}$, the next triple
$\{a_2,a_3,a_4\}=\{k+1,4k,9k+3\}$ has also appeared in the literature on the
extension problem \cite{HT}.

\begin{remark}
In the triple $\{a,b,a+b+2r\}$ one may discard either of the two smaller
elements before extending. Iterating gives a binary tree of regular triples.
The chain \eqref{eq:chain} is the branch that always discards the smallest
element. For example, the Pell triples $\{P_{2m},P_{2m+2},2P_{2m+2}\}$ lie on a
different branch.
\end{remark}

\section{Points from linear relations}

\begin{lemma}\label{lem:linear}
Let $a,b,c$ be pairwise distinct and nonzero, and let $\alpha,\beta,\gamma$ be
rational numbers with $\alpha\neq0$, $\alpha+\beta+\gamma\neq0$ and
\[
\alpha a+\beta b+\gamma c=0.
\]
Put $x_a=(\beta+\gamma)/(\alpha a)$. Then
\begin{equation}\label{eq:lin}
(ax_a+1)(bx_a+1)(cx_a+1)=-\alpha\beta\gamma(\alpha+\beta+\gamma)\cdot\frac{(b-c)^2}{\alpha^4a^2}.
\end{equation}
Hence $x_a$ is the $x$-coordinate of a rational point on \eqref{eq:curve} if
and only if $-\alpha\beta\gamma(\alpha+\beta+\gamma)$ is a square. The analogous
statements hold for $x_b=(\alpha+\gamma)/(\beta b)$ and
$x_c=(\alpha+\beta)/(\gamma c)$ (when $\beta\ne0$, respectively $\gamma\ne0$).
\end{lemma}

\begin{proof}
Clearly $ax_a+1=(\alpha+\beta+\gamma)/\alpha$. Using $\alpha a=-\beta b-\gamma c$, we get
\[
bx_a+1=\frac{(\beta+\gamma)b+\alpha a}{\alpha a}=\frac{\gamma(b-c)}{\alpha a},\qquad
cx_a+1=\frac{(\beta+\gamma)c+\alpha a}{\alpha a}=\frac{\beta(c-b)}{\alpha a}.
\]
Multiplying the three factors gives \eqref{eq:lin}. The expression
$-\alpha\beta\gamma(\alpha+\beta+\gamma)$ is symmetric, which gives the last
statement.
\end{proof}

Rescaling $(\alpha,\beta,\gamma)$ by $\lambda$ multiplies
$-\alpha\beta\gamma(\alpha+\beta+\gamma)$ by $\lambda^4$, so the square-class
condition depends only on the relation itself.

\section{The linear relation in the chain}

\begin{lemma}\label{lem:rel}
For every $n$ and every $k$,
\begin{equation}\label{eq:rel}
F_{n+1}F_{n+2}\,a_n+F_nF_{n+2}\,a_{n+1}-F_nF_{n+1}\,a_{n+2}=0.
\end{equation}
Moreover, let $n\ge1$ and $(\alpha,\beta,\gamma)\in\Q^3$. Then
$\alpha a_n(k)+\beta a_{n+1}(k)+\gamma a_{n+2}(k)=0$ holds for all $k$ if and
only if $(\alpha,\beta,\gamma)$ is a rational multiple of
$(F_{n+1}F_{n+2},\,F_nF_{n+2},\,-F_nF_{n+1})$.
\end{lemma}

\begin{proof}
Since $a_m=F_mH_m$, the left-hand side of \eqref{eq:rel} equals
$F_nF_{n+1}F_{n+2}\,(H_n+H_{n+1}-H_{n+2})$, which vanishes because $H$ is of
Fibonacci type. By linearity, every rational multiple of
$w=(F_{n+1}F_{n+2},F_nF_{n+2},-F_nF_{n+1})$ gives a relation.

Conversely, write $a_m(k)=kF_m^2+F_mF_{m-3}$ and put
\[
u=(F_n^2,F_{n+1}^2,F_{n+2}^2),\qquad
v=(F_nF_{n-3},F_{n+1}F_{n-2},F_{n+2}F_{n-1}).
\]
Since $\alpha,\beta,\gamma$ do not depend on $k$, the relation holds for all $k$
if and only if the coefficients of $k^1$ and $k^0$ vanish, that is, if and
only if $(\alpha,\beta,\gamma)$ is orthogonal to both $u$ and $v$. The
$2\times2$ minor of the matrix with rows $u,v$ formed by the first two columns
equals
\[
F_n^2\,F_{n+1}F_{n-2}-F_{n+1}^2\,F_nF_{n-3}
=F_nF_{n+1}\bigl(F_nF_{n-2}-F_{n+1}F_{n-3}\bigr)=-2(-1)^nF_nF_{n+1},
\]
by the d'Ocagne-type identity $F_{n+1}F_{n-3}-F_nF_{n-2}=2(-1)^n$. For $n\ge1$
this is nonzero, so $u$ and $v$ are linearly independent and the space of
$(\alpha,\beta,\gamma)\in\Q^3$ orthogonal to both is one-dimensional. It
contains $w$, which is nonzero for $n\ge1$, hence it is spanned by $w$.
\end{proof}

\begin{proof}[Proof of Theorem~\ref{thm:unique}]
Take
\[
(\alpha,\beta,\gamma)=(F_{n+1}F_{n+2},\,F_nF_{n+2},\,-F_nF_{n+1}).
\]
Then
$-\alpha\beta\gamma=(F_nF_{n+1}F_{n+2})^2$, and
\[
\alpha+\beta+\gamma=F_{n+2}^2-F_nF_{n+1}=F_{n+1}^2+F_nF_{n+1}+F_n^2=2F_{n+1}^2-(-1)^n,
\]
where the last step uses $F_{n+1}^2-F_nF_{n+1}-F_n^2=(-1)^n$. This quantity
is positive for $n\ge1$. By Lemmas~\ref{lem:linear} and~\ref{lem:rel}, the
construction yields a point over $\Q(k)$ if and only if
\[
y^2-2F_{n+1}^2=(-1)^{n+1}
\]
has an integer solution $y$.

All non-negative solutions $(y,x)$ of $y^2-2x^2=\pm1$ have $x=P_j$, a Pell
number ($P_0=0$, $P_1=1$, $P_{j+2}=2P_{j+1}+P_j$). Hence $F_{n+1}$ is
simultaneously a Fibonacci and a Pell number. By Alekseyev's theorem
\cite{Al}, $F_{n+1}\in\{0,1,2,5\}$, so $n+1\in\{0,1,2,3,5\}$. For $n\ge1$ the
remaining candidates give
\[
n=1:\ 2\cdot1+1=3,\qquad n=2:\ 2\cdot4-1=7,\qquad n=4:\ 2\cdot25-1=49=7^2.
\]
Only $n=4$ yields a square.
\end{proof}

\begin{remark}
For $n=0$ one also gets a square, $2F_1^2-1=1$, but the triple contains
$a_0=0$ and is degenerate.
\end{remark}

\section{\texorpdfstring{The family $\{9k+3,25k+5,64k+16\}$}{The family 9k+3, 25k+5, 64k+16}}\label{sec:family}

Put $a=9k+3$, $b=25k+5$, $c=64k+16$. One checks directly that
\[
ab+1=(15k+4)^2,\qquad ac+1=(24k+7)^2,\qquad bc+1=(40k+9)^2,
\]
and that the specialization $E_{4,k_0}$, $k_0\in\Q$, is nonsingular unless
\[
k_0\in\{-\tfrac13,-\tfrac14,-\tfrac15,-\tfrac18,-\tfrac{11}{39},-\tfrac{13}{55}\}.
\]
For $n=4$ the coefficients in \eqref{eq:rel} are
\[
(\alpha,\beta,\gamma)=(F_5F_6,\,F_4F_6,\,-F_4F_5)=(40,24,-15),
\]
so the relation reads
\[
40a+24b-15c=0,\qquad -\alpha\beta\gamma(\alpha+\beta+\gamma)=40\cdot24\cdot15\cdot49=840^2.
\]
Applying Lemma~\ref{lem:linear} with $x_a$, $x_b$ and $x_c$, respectively,
yields the points
\begin{align*}
R_1&=\left(\frac{3}{40(3k+1)},\ \frac{7(39k+11)}{40(3k+1)}\right),\\
R_2&=\left(\frac{5}{24(5k+1)},\ \frac{7(55k+13)}{24(5k+1)}\right),\\
R_3&=\left(-\frac{4}{15(4k+1)},\ \frac{7(8k+1)}{15(4k+1)}\right).
\end{align*}
For $R_1$, for example,
\[
ax+1=\frac{49}{40},\quad bx+1=\frac{39k+11}{8(3k+1)},\quad cx+1=\frac{39k+11}{5(3k+1)}.
\]

Write $T_a=(-1/a,0)$, $T_b=(-1/b,0)$, $T_c=(-1/c,0)$. A direct computation over
$\Q(k)$ (done with PARI/GP \cite{PARI}) gives
\begin{equation}\label{eq:Rrel}
R_1+R_2=T_c,\qquad R_1-R_3=T_b,\qquad R_2+R_3=T_a.
\end{equation}
So $R_2$ and $R_3$ agree with $\mp R_1$ modulo torsion, and we put $R=R_1$.

\subsection*{The Weierstrass model}
The substitution $X=abc\,x$, $Y=abc\,y$ transforms $E_{4,k}$ into
\[
Y^2=(X-e_1)(X-e_2)(X-e_3),\qquad e_1=-bc,\ e_2=-ac,\ e_3=-ab,
\]
with $e_i\in\Z[k]$. Here
\[
e_1-e_2=-32(4k+1)(8k+1),\quad
e_2-e_3=-3(3k+1)(39k+11),\quad
e_3-e_1=5(5k+1)(55k+13),
\]
so all the relevant polynomials factor into linear factors over $\Z$. In this
model the points $P$ and $R$ become
\[
P=(0,\;abc),\qquad R=\bigl(18(4k+1)(5k+1),\;42(4k+1)(5k+1)(39k+11)\bigr),
\]
and
\begin{align*}
P+R&=\Bigl(-\tfrac{80}{9}(3k+1)(6k+1),\;-\tfrac{160}{27}(3k+1)(9k+2)(39k+11)\Bigr),\\
P-R&=\bigl(80(3k+1)(60k+17),\;1600(3k+1)(10k+3)(39k+11)\bigr).
\end{align*}

\subsection*{The elliptic surface}
Since $e_1,e_2,e_3$ have degree $2$ in $k$, the Weierstrass coefficients
$a_2,a_4,a_6$ have degrees $2,4,6$, and the equation defines an elliptic
surface $\mathcal S\to\mathbb P^1$ over $\overline{\Q}$. Its discriminant is
\[
16(e_1-e_2)^2(e_2-e_3)^2(e_3-e_1)^2
=\kappa\,\bigl((4k+1)(8k+1)(3k+1)(39k+11)(5k+1)(55k+13)\bigr)^2
\]
with a nonzero constant $\kappa$. The six linear factors have distinct roots,
and at each root exactly two of $e_1,e_2,e_3$ coincide, so $\mathcal S$ has
six singular fibers of type $I_2$ at finite places. The leading coefficients
of $e_1,e_2,e_3$ are $-1600,-576,-225$, which are pairwise distinct, so the
fiber at $k=\infty$ is smooth. Hence the discriminant has degree $12$, the
Euler number of $\mathcal S$ is $12$, and $\mathcal S$ is a rational elliptic
surface with singular fibers $6I_2$; its $j$-invariant is non-constant (see
the proof of Theorem~\ref{thm:main}(iii) below).

By the Shioda--Tate formula \cite{Sh90,SS19},
\[
\rank E_{4,k}(\overline{\Q}(k))=\rho(\mathcal S)-2-\sum_v(m_v-1)=10-2-6=2,
\]
where $\rho(\mathcal S)=10$ is the Picard number of a rational elliptic
surface and $m_v=2$ is the number of components of a fiber of type $I_2$.

For a rational elliptic surface the height of a section $Q$ is
\[
\langle Q,Q\rangle=2+2(Q\cdot O)-\sum_v\operatorname{contr}_v(Q),
\]
where $\operatorname{contr}_v(Q)=1/2$ if $Q$ meets the non-identity component of
the $I_2$ fiber at $v$, and $0$ otherwise \cite{Sh90,SS19}. The four sections
$P$, $R$, $P+R$, $P-R$ above are polynomial in $k$, so they are integral,
that is, $Q\cdot O=0$. In the Weierstrass model, an integral section meets the
non-identity component of the $I_2$ fiber at a root of $e_i-e_j$ exactly when
it passes through the node $(X,Y)=(e_i,0)$ there. From the formulas above one
reads off:
\[
\begin{array}{c|c|c}
\text{section} & \text{meets the non-identity component at} & \text{height}\\ \hline
P & 4k+1,\ 3k+1,\ 5k+1 & 1/2\\
R & 4k+1,\ 5k+1,\ 39k+11 & 1/2\\
P\pm R & 3k+1,\ 39k+11 & 1
\end{array}
\]
For example, at $k=-1/4$ we have $c=0$, so $e_1=e_2=0$, and both $P$ and $R$
pass through $(0,0)$. Consequently
$\langle P,R\rangle=\tfrac12\bigl(\langle P+R,P+R\rangle-\langle P,P\rangle-
\langle R,R\rangle\bigr)=0$, and the height pairing matrix of $P,R$ is
$\operatorname{diag}(1/2,1/2)$, with determinant $1/4$.

Finally, let $L=E_{4,k}(\overline{\Q}(k))/E_{4,k}(\overline{\Q}(k))_{\rm tors}$
be the Mordell--Weil lattice. For a rational elliptic surface whose reducible
fibers are $6I_2$, the determinant formula \cite{Sh90,SS19} reads
\[
\det L=\frac{|E_{4,k}(\overline{\Q}(k))_{\rm tors}|^2}{2^6}.
\]
The torsion subgroup contains the four $2$-torsion points, so
$\det L\ge 16/64=1/4$. On the other hand, $P$ and $R$ span a sublattice of $L$
of rank $2=\rank L$ and determinant $1/4$, so $\det L\le1/4$, with equality
only if they span $L$. Hence
$|E_{4,k}(\overline{\Q}(k))_{\rm tors}|=4$, $\det L=1/4$, and
\begin{equation}\label{eq:MW}
E_{4,k}(\overline{\Q}(k))=\Z P\oplus\Z R\oplus\{O,T_a,T_b,T_c\}.
\end{equation}
All these points are defined over $\Q(k)$.

\subsection*{A specialization check}
The upper bound in Theorem~\ref{thm:main}(ii) can also be obtained from an
injective specialization. We record this argument, since the same method is
used in the proof of Theorem~\ref{thm:rank3}. We use the criterion of Gusi\'c and Tadi\'c
\cite{GT}. Suppose that the specialization at $k_0\in\Q$ is nonsingular and
that, for each $i$, every nonconstant square-free divisor of
$(e_i-e_j)(e_i-e_l)$ in $\Z[k]$ takes a non-square value at $k_0$. Then the
specialization homomorphism $E_{4,k}(\Q(k))\to E_{4,k_0}(\Q)$ is injective.

For this we need a specialization that is injective and has rank $2$. The value $k_0=13$ is the smallest positive integer with both
properties: for $k_0\in\{1,2,6,12\}$, where the rank is also $2$, the factor
$4k+1$ takes the values $5,9,25,49$, so the divisor $4k+1$ (multiplied by the
constant $5$ when $k_0=1$) has a square value and the criterion fails.

Here $E_{4,13}$ is induced by $\{120,330,848\}$. The linear factors take the values
\[
\begin{array}{cccccc}
4k+1 & 8k+1 & 5k+1 & 55k+13 & 3k+1 & 39k+11\\ \hline
53 & 3\cdot5\cdot7 & 2\cdot3\cdot11 & 2^3\cdot7\cdot13 & 2^3\cdot5 & 2\cdot7\cdot37
\end{array}
\]
and the contents of the three products $(e_i-e_j)(e_i-e_l)$ are $160$, $-96$
and $15$.

For $i=1$, any divisor containing $4k+1$, $5k+1$ or $55k+13$ has a value
divisible to an odd power by $53$, $11$ or $13$, respectively. These primes
occur nowhere else in this product. The remaining divisors are
$d(8k+1)$ with $d\mid 10$ square-free, and their values are not squares
because of the primes $3$ and $7$.

For $i=2$, the primes $53$ (from $4k+1$) and $37$ (from $39k+11$) occur only
once. Among the products of the remaining factors $8k+1$ and $3k+1$, with any
square-free constant dividing $96$, the primes $5$ or $7$ survive.

For $i=3$, the primes $11$, $13$ and $37$ isolate the factors $5k+1$,
$55k+13$ and $39k+11$. The remaining divisors $d(3k+1)$ with $d\mid15$ give
values with $2$ to an odd power.

Hence the specialization at $k_0=13$ is injective. Moreover,
$\rank E_{4,13}(\Q)=2$: PARI/GP and Magma both give matching lower and upper
bounds, and the Magma computation is unconditional. This gives
$\rank E_{4,k}(\Q(k))\le2$ independently of the Shioda--Tate argument. At
$k_0=13$ the canonical height pairing matrix of $P$ and $R$ has determinant
$\approx 8.761$ (PARI/GP and Magma).

\begin{proof}[Proof of Theorem~\ref{thm:main}]
(i) Membership of $R$ was shown above. By the computation of heights above,
the height pairing matrix of $P$ and $R$ is $\operatorname{diag}(1/2,1/2)$,
which is non-degenerate, so $P$ and $R$ are independent.

(ii) This is \eqref{eq:MW}: the Mordell--Weil group over
$\overline{\Q}(k)$ is generated by $P$, $R$ and the $2$-torsion points, all
of which are defined over $\Q(k)$. Hence
$E_{4,k}(\Q(k))=E_{4,k}(\overline{\Q}(k))$, its torsion subgroup is
$\{O,T_a,T_b,T_c\}\cong\Z/2\Z\times\Z/2\Z$, and its rank is $2$.

(iii) In the model above, the Legendre parameter
\[
\lambda=\frac{e_3-e_1}{e_2-e_1}=\frac{5(5k+1)(55k+13)}{32(4k+1)(8k+1)}
\]
is non-constant, hence so is $j(E_{4,k})=2^8(\lambda^2-\lambda+1)^3/\bigl(\lambda^2(\lambda-1)^2\bigr)$.
Thus $E_{4,k}$ is not isotrivial, and in particular its
$\Q(k)/\Q$-trace is zero. Silverman's specialization theorem
\cite[Theorem~C, p.~208]{Si}, applied with $C=\mathbb P^1$, $K=\Q$ and $d=1$,
shows that the specialization map $E_{4,k}(\Q(k))\to E_{4,k_0}(\Q)$ is
injective for all but finitely many $k_0\in\Q$ at which $E_{4,k_0}$ is
nonsingular. For every such $k_0$ we get
$\rank E_{4,k_0}(\Q)\ge\rank E_{4,k}(\Q(k))=2$ by~(ii).
\end{proof}

\begin{remark}
The specialization check above also succeeds at
$k_0\in\{23,26,34,41,43,58\}$. At each of these points the specialized rank is
also $2$, as confirmed by both PARI/GP and Magma.
\end{remark}

\begin{remark}
Dujella's point $Q_m$ from \cite{Du26} does not arise from
Lemma~\ref{lem:linear}. For $Q_m$ the values $ax+1$, $bx+1$, $cx+1$ are
$F_{2m+1}/(F_{m+1}F_{m+2})$, $F_{2m+1}/(L_mF_{m+2})$ and $1/(F_{m+1}L_m)$,
none of which is constant. Dujella's formula
$x=-F_{m-1}/(L_mF_{m+1}F_{m+2})$ does not give a point for even $m$; for
$m=4$ it gives $x=-1/140$, which is not the $x$-coordinate of a rational
point on $E_4$. We searched for analogues of $Q_m$ on chains
$a_n=G_nH_n$ as in Proposition~\ref{prop:chain}. The search covered
$-5\le G_0,G_1,H_0,H_1\le7$, $\Delta=\pm2$, and points
$x=\pm t/D$ where $D$ is a product of one factor $G_{n+i}$ or $H_{n+i}$ for each
$i=0,1,2$, and $t\in\{G_{n+j},H_{n+j}:-2\le j\le3\}$. A point counted only if
it was valid for all $n\in[3,16]$ of a fixed parity. Only the
Fibonacci--Lucas chain and its index shifts produced such points. This
suggests that the point $Q_m$ is specific to the identity $F_{2m}=F_mL_m$.
\end{remark}

\subsection*{A rank-three subfamily}
Since $a_3,a_4,a_5$ are consecutive terms of the chain,
Proposition~\ref{prop:chain} gives
\[
4k\,a+1=(6k+1)^2,\qquad 4k\,b+1=(10k+1)^2 .
\]
Hence $\{4k,a,b,c\}$ is a rational Diophantine quadruple as soon as
$4k\,c+1=256k^2+64k+1$ is a square, that is, as soon as $(16k+2)^2-w^2=3$
for some $w$. This conic is parametrized by
\[
16k+2=\frac{t^2+3}{2t},\qquad w=\frac{t^2-3}{2t},\qquad
k=\frac{(t-1)(t-3)}{32t}.
\]
For this $k$, the three factors $a\,x+1$, $b\,x+1$, $c\,x+1$ are squares in
$\Q(t)$ at $x=4k$, which gives the point $Q$ of Theorem~\ref{thm:rank3}.

Put $A=3(3t^2+20t+9)$, $B=5(5t^2+12t+15)$ and $C=64(t+1)(t+3)$, so that
$a=A/(32t)$, $b=B/(32t)$ and $c=C/(32t)$. Then $E_{4,k}$ is isomorphic over
$\Q(t)$ to
\[
Y^2=(X-e_1)(X-e_2)(X-e_3),\qquad e_1=-BC,\ e_2=-AC,\ e_3=-AB,
\]
with $e_i\in\Z[t]$, and
\begin{align*}
e_1-e_2&=-1024(t+1)(t+3)(t^2+3),\\
e_2-e_3&=-3(3t^2+20t+9)(13t+9)(3t+13),\\
e_3-e_1&=5(5t^2+12t+15)(11t+15)(5t+11).
\end{align*}

\begin{proof}[Proof of Theorem~\ref{thm:rank3}]
The quadruple and the point $Q$ were obtained above. At $t_0=7$, i.e.\
$k_0=3/28$, the determinant of the canonical height pairing matrix of the
specializations of $P$, $R$, $Q$ is $\approx30.22\neq0$ (PARI/GP and Magma).
Since specialization is a homomorphism, $P$, $R$, $Q$ are independent over
$\Q(t)$, and $\rank E_{4,k}(\Q(t))\ge3$.

For the upper bound we apply the criterion of Gusi\'c and Tadi\'c \cite{GT}
at $t_0=1/7$, i.e.\ $k_0=15/28$, where the specialization is nonsingular.
For each factor $f$ we have $f(1/7)=7^{-\deg f}\,\tilde f$ with
$\tilde f\in\Z$, and the values $\tilde f$ are
\[
\begin{array}{ccccccccc}
t+1 & t+3 & 5t+11 & 11t+15 & 3t+13 & 13t+9 & t^2+3 & 3t^2+20t+9 & 5t^2+12t+15\\ \hline
2^3 & 2\cdot11 & 2\cdot41 & 2^2\cdot29 & 2\cdot47 & 2^2\cdot19 & 2^2\cdot37 & 2^3\cdot73 & 2^3\cdot103
\end{array}
\]
The contents of the three products $(e_i-e_j)(e_i-e_l)$ are $2^{10}\cdot5$,
$-2^{10}\cdot3$ and $15$. Each factor other than $t+1$ has a value containing
a prime ($11,41,29,47,19,37,73$ or $103$) to the first power that occurs in no
other value and in no content, so every divisor containing such a factor
takes a non-square value. The only remaining nonconstant divisors are
$d(t+1)$ with $d$ square-free, $d\mid 2\cdot3\cdot5$; their values are
$d\cdot2^3/7$, which are not squares because of the prime $7$. Hence the
criterion holds and the specialization map at $t_0=1/7$ is injective (this
was also checked with PARI/GP and Magma). Both
PARI/GP's \texttt{ellrank} and Magma's \texttt{RankBounds} give
$\rank E_{4,15/28}(\Q)=3$, and $E_{4,15/28}(\Q)_{\rm tors}\cong\Z/2\Z\times\Z/2\Z$.
Therefore $\rank E_{4,k}(\Q(t))\le3$. Finally, the injective specialization
map embeds $E_{4,k}(\Q(t))_{\rm tors}$ into
$E_{4,15/28}(\Q)_{\rm tors}\cong\Z/2\Z\times\Z/2\Z$, while the three
$2$-torsion points are defined over $\Q(t)$; this gives the torsion
statement.
\end{proof}

\begin{remark}
At $x=4k$ all three factors $a_ix+1$ are squares, so $Q-P\in2E_{4,k}(\Q(t))$.
The equation $u^2-w^2=3$ has integer solutions only with $u=\pm2$, so the
family contains no positive integer $k$, which explains why it is invisible
in the data of Section~\ref{sec:data}. Positive values of $k$ correspond to
$t>3$ or $0<t<1$. The criterion of \cite{GT} also holds at $t_0=5/2$, where
the specialized rank is again $3$ (PARI/GP and Magma).
\end{remark}

\section{Numerical data}\label{sec:data}

All ranks below were computed with \texttt{ellrank} in PARI/GP 2.19.1
\cite{PARI}. Unless indicated otherwise, the lower and upper bounds coincide.
All entries of Table~\ref{tab:chain} were independently confirmed
with Magma's \texttt{RankBounds} (Magma V2.24) \cite{Magma}.
The PARI/GP and Magma scripts used to verify all computations in this
paper, together with their outputs and the data for $k\le1000$, are
available at
\url{https://github.com/ilkerinam/diophantine-chains-verification}.

\subsection*{Ranks along the chain}
Table~\ref{tab:chain} lists $\rank E_{n,k}(\Q)$ for $1\le n\le6$ and
$2\le k\le31$. The row $n=4$ is the only one whose entries never drop below $2$.
This agrees with Theorems~\ref{thm:main} and~\ref{thm:unique}. The row $n=1$
is the family $\{k-1,k+1,4k\}$ of \cite{Du00}. The column $k=2$ is the
Fibonacci family, where $E_{n,2}$ is Dujella's $E_n$.

\begin{table}[ht]
\centering\small
\setlength{\tabcolsep}{3.2pt}
\begin{tabular}{c|ccccccccccccccc}
\toprule
$n\backslash k$ & 2&3&4&5&6&7&8&9&10&11&12&13&14&15&16\\ \midrule
1 &1&1&2&1&2&1&1&1&2&2&1&1&3&2&2\\
2 &1&1&2&2&2&1&2&1&2&2&1&1&1&2&1\\
3 &2&2&1&1&1&1&2&1&2&2&2&3&3&2&3\\
4 &2&3&3&3&2&3&3&3&3&3&2&2&3&2&3\\
5 &3&1&3&3&3&4&2&1&3&2&2&1&2&2&2\\
6 &1&1&2&2&1&1&1&4&3&2&1&1&3&3&2\\ \bottomrule
\end{tabular}

\medskip
\begin{tabular}{c|ccccccccccccccc}
\toprule
$n\backslash k$ & 17&18&19&20&21&22&23&24&25&26&27&28&29&30&31\\ \midrule
1 &1&1&2&2&2&2&2&1&2&1&2&1&1&2&3\\
2 &2&1&1&2&1&2&3&1&1&3&1&1&2&2&1\\
3 &3&2&2&1&1&3&2&2&3&4&4&3&2&1&3\\
4 &3&3&4&3&3&3&2&2&3&2&3&3&3&2&3\\
5 &1&2&1&2&1&2&1&1&2&2&1&3&2&2&1\\
6 &3&2&1&2&1&2&2&2&1&2&2&2&2&1&1\\ \bottomrule
\end{tabular}
\caption{$\rank E_{n,k}(\Q)$.}\label{tab:chain}
\end{table}

\subsection*{The family $n=4$}
For $1\le k\le100$ all ranks were determined, and in every case the rank
parity agrees with the root number $W(E_{4,k})$, that is,
$(-1)^{\rank E_{4,k}(\Q)}=W(E_{4,k})$, as predicted by the parity conjecture
(a consequence of the conjecture of Birch and Swinnerton-Dyer). All values were confirmed
with Magma: unconditionally for $k\le69$, and assuming GRH for
$70\le k\le100$, where the unconditional class group computations
became prohibitively slow. The distribution is:
\[
\begin{array}{c|cccc}
\rank & 2 & 3 & 4 & 5\\ \hline
W & +1 & -1 & +1 & -1\\
\#\{k\le100\} & 24 & 51 & 21 & 4
\end{array}
\]
The ranks $4$ occur for
\[
k\in\{19,33,35,38,42,44,47,49,56,61,63,64,68,73,78,80,85,87,93,97,98\},
\]
and
the ranks $5$ for $k\in\{50,62,84,100\}$.

\subsection*{The family $n=4$ for $k\le1000$}
We extended the computation to $1\le k\le1000$. Part of these computations
is conditional on GRH\footnote{The GRH assumption in Magma's class group
computations concerns Dedekind zeta functions of number fields. Proofs of the
Riemann hypothesis for Dedekind zeta functions of totally real and of CM number
fields have recently been announced \cite{Ax26}, and an announcement covering
arbitrary number fields has been made by L.~Alp\"oge; see the discussion in
\cite{DuWeb}. These should be distinguished from the Riemann hypothesis for
Dirichlet $L$-functions, which by itself does not cover the class group
computations used here. It would suffice if all auxiliary number fields used
in these computations were abelian over $\Q$, since their Dedekind zeta
functions would then be products of Dirichlet $L$-functions; we have not
checked this. Since the proofs mentioned above have not yet been
independently verified, we state the results that depend on them as
conditional on GRH.}: for
$101\le k\le1000$ we used Magma's \texttt{RankBounds} with
\texttt{SetClassGroupBounds("GRH")}, together with PARI/GP's \texttt{ellrank}.
The two programs agree wherever both determine the rank. For $17$ values of
$k$, Magma gives the bounds $[2,3]$ while PARI/GP finds three independent
points, so that the rank is $3$.

We also computed the $2$-Selmer group of every curve $E_{4,k}$, $k\le1000$,
with Magma's \texttt{TwoSelmerGroup}. Since $E_{4,k}$ has full rational
$2$-torsion, this is a complete $2$-descent over $\Q$, which involves no class
group computations and is unconditional. Let $s_k$ denote the $2$-Selmer rank,
that is, $\dim_{\mathbb F_2}\mathrm{Sel}_2(E_{4,k}/\Q)-2$, so that
$\rank E_{4,k}(\Q)\le s_k$ and $s_k-\rank E_{4,k}(\Q)=\dim_{\mathbb F_2}
\Sha(E_{4,k}/\Q)[2]$. The lower bounds for the rank come from explicit
independent points and are unconditional. Hence the rank is determined
unconditionally whenever the number of independent points found equals $s_k$.
This is the case for $794$ of the $924$ curves with $70\le k\le1000$ whose rank
was determined, so that, together with the unconditional Magma computations
for $k\le69$, the rank of $863$ curves is known unconditionally. Only the
remaining $130$ values depend on GRH.

Among the $1000$ curves $E_{4,k}$, $k\le1000$, the rank was determined for
$993$, with the following distribution:
\[
\begin{array}{c|ccccc}
\rank & 2 & 3 & 4 & 5 & 6\\ \hline
W & +1 & -1 & +1 & -1 & +1\\
\#\{k\le1000\} & 311 & 479 & 175 & 27 & 1
\end{array}
\]
The unique curve of rank $6$ is $E_{4,315}$, induced by
$\{2838,7880,20176\}$. In every determined case the rank parity agrees with the
root number. For $k\in\{617,677,782\}$ we did not run Magma; here PARI/GP
finds three independent points and $s_k=3$, so the rank is $3$
unconditionally. For the remaining seven values,
$k\in\{105,177,485,744,862,892,906\}$, the rank is not determined: for
$k=105$ the Magma computation did not finish in reasonable time, and we did
not run Magma on the other six values, since their PARI/GP bounds were not
sharp. For these seven values $W=+1$ and $s_k=4$, and the specializations of
$P$ and $R$ are independent, so the rank is $2$, $3$ or $4$, and it is $2$ or
$4$ if $\Sha(E_{4,k}/\Q)$ is finite. In total, $494$ of the curves have
$W=+1$ and $506$ have $W=-1$.

For every $k\le1000$ the parity of $s_k$ agrees with the root number. The
$2$-Selmer ranks are distributed as follows, together with the ranks where
these are determined:
\[
\begin{array}{c|ccccc}
s_k & 2 & 3 & 4 & 5 & 6\\ \hline
\#\{k\le1000\} & 222 & 439 & 266 & 67 & 6\\
\text{rank }=s_k & 222 & 439 & 171 & 27 & 1\\
\text{rank }=s_k-2 & - & - & 88 & 40 & 4\\
\text{rank }=s_k-4 & - & - & - & - & 1\\
\text{rank not determined} & - & - & 7 & - & -
\end{array}
\]
Thus $\Sha(E_{4,k}/\Q)[2]$ is trivial for $860$ of the $993$ curves of
determined rank, has dimension $2$ for $132$ of them and dimension $4$ for one
of them ($k=582$, with $s_k=6$ and rank $2$). In particular, the large ranks
are accompanied by large $2$-Selmer groups: $272$ of the $494$ curves with
$W=+1$ have $s_k\ge4$, and $176$ of the $265$ of these whose rank is
determined have rank at least $4$.

The proportion of curves with $W=+1$ and rank at least $4$ remains roughly
stable along the range:
\[
\begin{array}{c|ccccc|c}
k & 1\text{--}100 & 101\text{--}250 & 251\text{--}500 & 501\text{--}750 & 751\text{--}1000 & 1\text{--}1000\\ \hline
\#\{W=+1,\ \rank\ge4\} & 21 & 27 & 44 & 39 & 45 & 176\\
\#\{W=+1\} & 45 & 71 & 128 & 120 & 123 & 487\\
\text{proportion} & 47\% & 38\% & 34\% & 32\% & 37\% & 36\%
\end{array}
\]
Here only curves of determined rank are counted. Among the $506$ curves of
determined rank with $W=-1$, $27$ (about $5\%$) have rank $5$.

The \emph{minimalist conjecture} asserts, roughly, that in a family of
elliptic curves of generic rank $r$, the specializations outside a set of
density zero have the smallest rank allowed by the parity conjecture, that is,
rank $r$ or $r+1$ according to the root number; see \cite{BMSW} for a
discussion of this conjecture and of its tension with numerical data. For
$E_{4,k}$ we have $r=2$ by Theorem~\ref{thm:main}, so the conjecture predicts
rank $2$ when $W=+1$ and rank $3$ when $W=-1$. The data deviate from this
noticeably: for $k\le100$, $21$ of the $45$ curves with $W=+1$ have rank $4$,
and for $k\le1000$ the proportion of curves with $W=+1$ and rank at least $4$
stays at about one third. Since the conjecture is asymptotic and the
range $k\le1000$ is still small, this is not evidence against it, but it
suggests that the family has more structure than the two generic points
explain. The $2$-Selmer data above show that the phenomenon is already
visible at the level of $2$-Selmer groups: the $2$-Selmer ranks themselves are
frequently larger than the minimal value allowed by the root number.

Theorem~\ref{thm:rank3} gives a subfamily of generic rank $3$. Some of its
specializations have even larger rank; for instance, the rank is $5$ at
$t_0=11$, $2/7$ and $7/4$ (PARI/GP and Magma). Since this subfamily contains
no positive integer values of $k$, it cannot by itself explain the large ranks
observed above.

\begin{question}
Is there a subfamily of $E_{4,k}$, parametrized by a curve of genus $0$ or $1$,
with rank at least $4$ over its function field?
\end{question}

\begin{question}
Assuming $\rank E_{4,k}(\Q)=2$, can all integer points on $E_{4,k}$ be
determined, in analogy with \cite[Theorem~1.1(iii)]{Du26}? A first step would
be to show that, under this assumption, the specializations of $P$ and $R$
generate $E_{4,k}(\Q)$ modulo $2E_{4,k}(\Q)$ and torsion. Since all
differences $e_i-e_j$ factor into linear forms, the $2$-descent eliminations
seem tractable. A related problem is whether the triples
$\{9k+3,25k+5,64k+16\}$ have a unique extension to a Diophantine quadruple,
which does not follow from the elimination of integer points outside the
class of $P$ alone.
\end{question}

\begin{question}
What happens along other branches of the tree of regular triples, for example
the branch containing the Pell triples $\{P_{2m},P_{2m+2},2P_{2m+2}\}$?
\end{question}

\begin{remark}
We also examined the Diophantine $D(-1)$-triples
$\{F_{2m-1},F_{2m+1},F_{2m+3}\}$ and the $D(\mp5)$-triples formed by Lucas
numbers. In these cases we found no systematic points. The observed ranks were
mostly $0$ in the first family and mostly $1$ in the second, and the rank-one
generators had large height.
\end{remark}

\section*{Acknowledgments}
We are grateful to Andrej Dujella for many valuable suggestions on an earlier
version of this paper; in particular, the Shioda--Tate argument in
Section~\ref{sec:family} is due to him.
The first author was supported by the National Research Foundation of Korea (NRF) grant funded by the Korean government (MSIT) (no. RS-2024-00339854). The second author thanks the Department of Mathematics of Kyungpook National
University for its kind hospitality during his visit, when part of this work
was carried out.

\section*{Declarations}

\smallskip
\noindent\textbf{Competing interests.} The authors have no competing
interests to declare.

\smallskip
\noindent\textbf{Data and code availability.} The PARI/GP and Magma scripts
used in this paper, their outputs, and the data for $k\le1000$ are available
at
\begin{center}
\url{https://github.com/ilkerinam/diophantine-chains-verification}.
\end{center}

\noindent\textbf{Use of AI tools.} The AI systems Claude Opus 5.5 and Claude Fable 5.2 (Anthropic) were used extensively in this work, including the exploratory computations, the
identification of the main construction and the preparation of a first draft of the manuscript. All results, proofs and computations were subsequently checked independently by the authors with PARI/GP and Magma, and the authors take full responsibility for the content of the paper.


\begin{thebibliography}{99}

\bibitem{Al}
M.~A. Alekseyev,
\emph{On the intersections of Fibonacci, Pell, and Lucas numbers},
Integers \textbf{11}, 3 (2011), 239--259.

\bibitem{Ax26}
Axiom Math,
\emph{The Extended Riemann Hypothesis for Dedekind zeta functions of totally
real fields}, preprint, hexagon:2611.01389 (2026),
\url{https://hexagonmath.org/2611.01389}.

\bibitem{BD}
A.~Baker and H.~Davenport,
\emph{The equations $3x^2-2=y^2$ and $8x^2-7=z^2$},
Quart. J. Math. Oxford Ser. (2) \textbf{20} (1969), 129--137.

\bibitem{BMSW}
B.~Bektemirov, B.~Mazur, W.~Stein and M.~Watkins,
\emph{Average ranks of elliptic curves: tension between data and conjecture},
Bull. Amer. Math. Soc. \textbf{44} (2007), 233--254.

\bibitem{Magma}
W.~Bosma, J.~Cannon and C.~Playoust,
\emph{The Magma algebra system. I. The user language},
J. Symbolic Comput. \textbf{24}, 3-4 (1997), 235--265.

\bibitem{DD02}
M.~N. Deshpande and A.~Dujella,
\emph{An interesting property of a recurrence related to the Fibonacci
sequence}, Fibonacci Quart. \textbf{40} (2002), 157--160.

\bibitem{Du96}
A.~Dujella,
\emph{Generalized Fibonacci numbers and the problem of Diophantus},
Fibonacci Quart. \textbf{34} (1996), 164--175.

\bibitem{Du97}
A.~Dujella,
\emph{The problem of the extension of a parametric family of Diophantine triples},
Publ. Math. Debrecen \textbf{51} (1997), 311--322.

\bibitem{Du00}
A.~Dujella,
\emph{A parametric family of elliptic curves},
Acta Arith. \textbf{94}, 1 (2000), 87--101.

\bibitem{Du01}
A.~Dujella,
\emph{Diophantine $m$-tuples and elliptic curves},
J. Th\'eor. Nombres Bordeaux \textbf{13}, 1 (2001), 111--124.

\bibitem{Du04}
A.~Dujella,
\emph{There are only finitely many Diophantine quintuples},
J. Reine Angew. Math. \textbf{566} (2004), 183--214.

\bibitem{Du24}
A.~Dujella,
\emph{Diophantine $m$-tuples and Elliptic Curves},
Developments in Mathematics, vol.~79, Springer, Cham, 2024.

\bibitem{Du26}
A.~Dujella,
\emph{Ranks and integer points on elliptic curves induced by Fibonacci triples},
arXiv:2609.01789 (2026).

\bibitem{DuWeb}
A.~Dujella,
\emph{History of elliptic curves rank records},
\url{https://web.math.pmf.unizg.hr/~duje/tors/rankhist.html}
(accessed December 2026).

\bibitem{GT}
I.~Gusi\'c and P.~Tadi\'c,
\emph{Injectivity of the specialization homomorphism of elliptic curves},
J. Number Theory \textbf{148} (2015), 137--152.



\bibitem{HT}
B.~He and A.~Togb\'e,
\emph{On the family of Diophantine triples $\{k+1,4k,9k+3\}$},
Period. Math. Hungar. \textbf{58} (2009), 59--70.

\bibitem{HTZ}
B.~He, A.~Togb\'e and V.~Ziegler,
\emph{There is no Diophantine quintuple},
Trans. Amer. Math. Soc. \textbf{371} (2019), 6665--6709.

\bibitem{OEIS}
OEIS Foundation Inc.,
\emph{The On-Line Encyclopedia of Integer Sequences},
\url{https://oeis.org}.

\bibitem{PARI}
The PARI~Group,
\emph{PARI/GP version 2.19.1}, Univ. Bordeaux, 2026,
\url{http://pari.math.u-bordeaux.fr/}.

\bibitem{SS19}
M.~Sch\"utt and T.~Shioda,
\emph{Mordell--Weil Lattices},
Ergebnisse der Mathematik und ihrer Grenzgebiete (3), vol.~70,
Springer, Singapore, 2019.

\bibitem{Sh90}
T.~Shioda,
\emph{On the Mordell--Weil lattices},
Comment. Math. Univ. St. Paul. \textbf{39} (1990), 211--240.

\bibitem{Si}
J.~H. Silverman,
\emph{Heights and the specialization map for families of abelian varieties},
J. Reine Angew. Math. \textbf{342} (1983), 197--211.

\end{thebibliography}
\end{document}